\documentclass[11pt,letterpaper]{article}
\usepackage[margin=1in]{geometry}
\usepackage[T1]{fontenc}
\usepackage{lmodern,amsmath,amssymb,amsthm,microtype}
\usepackage[colorlinks=true,linkcolor=blue,citecolor=blue,urlcolor=blue,
  bookmarksnumbered=true,
  pdftitle={The linear MDS conjecture},
  pdfkeywords={Linear MDS codes, arcs, Gale duality, affine fibres, Pfaffians}]{hyperref}

\newtheorem{theorem}{Theorem}[section]
\newtheorem{proposition}[theorem]{Proposition}
\newtheorem{lemma}[theorem]{Lemma}
\numberwithin{equation}{section}
\newcommand{\F}{\mathbb F}
\newcommand{\im}{\operatorname{im}}
\newcommand{\Sym}{\operatorname{Sym}}

\newcommand{\eps}{\varepsilon}
\newcommand{\ket}[1]{\mathbf e_{#1}}
\allowdisplaybreaks[2]
\DeclareRobustCommand{\ArticleEmails}{%
  \raggedright E-mail addresses: \textit{%
  \mbox{\href{mailto:bocongchen@foxmail.com}{bocongchen@foxmail.com} (B.~Chen)},
  \mbox{\href{mailto:jhuangmath@foxmail.com}{jhuangmath@foxmail.com} (J.~Huang)},
    \mbox{\href{mailto:mawuhao\_math@mail.scut.edu.cn}{mawuhao\_math@mail.scut.edu.cn} (H. Wu)},
  \mbox{\href{mailto:zghui@squ.edu.cn}{zghui@squ.edu.cn} (G.~Zhang)}.}}

\title{The linear MDS conjecture}
\author{Bocong Chen$^1$, Jing Huang$^2$, Hao Wu$^1$ and Guanghui Zhang$^3$%
  \thanks{\ArticleEmails}}
\date{\small
  $1.$ School of Mathematics, South China University of Technology, Guangzhou 510641, China\\
  $2.$ School of Mathematics and Information Science, Guangzhou University, Guangzhou 510006, China\\
  $3.$ School of Mathematics and Physics, Suqian University, Suqian, Jiangsu 223800, China}

\begin{document}
\maketitle

\begin{abstract}
We give a self-contained proof of the linear MDS conjecture
in all characteristics.
Let $q$ be a prime power and let $2\le k\le q$. We prove that
the maximum length of a linear maximum distance separable code
of dimension $k$ over $\F_q$ is $q+1$, except when $q$ is even
and $k\in\{3,q-1\}$, in which case the maximum length is $q+2$.


\end{abstract}

\section{Introduction}\label{sec:start}

Let $\F_q$ be the field of $q=p^f$ elements, where $p$ is prime.
A linear $[n,k,d]$ code over $\F_q$ is a $k$-dimensional subspace
of $\F_q^n$ with minimum Hamming distance $d$, the least number of
positions in which two distinct codewords differ. The code is
\emph{maximum distance separable} (MDS) if it attains the Singleton
bound $d\le n-k+1$~\cite{Singleton}.
Two distinct codewords can agree in at most $n-d$ positions,
and some pair agrees in exactly that many. Thus a code is MDS if
and only if any $k$ coordinates determine the entire word. For
fixed $q$ and $k$, how large can $n$ be if the code must correct
any $n-k$ erasures?

An \emph{arc of rank $k$} over a field is a family of at least $k$
labelled vectors in a $k$-dimensional space such that every $k$ with
distinct labels form a basis. The recovery condition says precisely
that the columns of a generator matrix form an arc. For $k\ge2$
these columns represent distinct points of the projective space
$\mathrm{PG}(k-1,q)$, no $k$ of them in a hyperplane.

For $2\le k\le q$, the extended Reed--Solomon code gives $q+1$
coordinates~\cite{BLsurvey}. Starting with the polynomial
evaluation construction of Reed and Solomon~\cite{RS}, evaluate
a polynomial of degree at most $k-1$ at every $t\in\F_q$ and
append its coefficient of $t^{k-1}$. The resulting generator matrix has columns
\[
  (1,t,\ldots,t^{k-1})^{\mathsf T}\quad(t\in\F_q),
  \qquad (0,\ldots,0,1)^{\mathsf T},
\]
which form an arc by the Vandermonde determinant and represent a
normal rational curve. Subsets give every length from $k$ to $q+1$.
The \emph{linear MDS conjecture} asserts that in this range of
dimensions the maximum length is $q+1$, except when $q$ is even
and $k\in\{3,q-1\}$, in which case it is $q+2$~\cite{BLsurvey}.

The question arose in finite geometry. Bose~\cite{Bose} determined
the maximum size of a planar arc, $q+1$ for odd $q$ and $q+2$ for
even $q$. Segre~\cite{SegreOvals} proved that for odd $q$ every
planar arc of size $q+1$ is a conic. For the same fields he also asked for the maximum size
of an arc in higher dimensions and for a description of the arcs
attaining it~\cite[pp.~358--359]{Segre}. We consider the first
question. The distinction matters since, as Glynn's $10$-arc in
$\mathrm{PG}(4,9)$ shows~\cite{Glynn}, an arc of size $q+1$
need not be a normal rational curve.

To obtain the upper bound $q+1$, it suffices to exclude arcs
of size $q+2$. At this length the ranks $k$ and $q+2-k$ are
interchangeable. A \emph{Gale dual} of a rank-$k$ matrix with
$n>k$ columns is a matrix whose rows form a basis of the
orthogonal complement of its row space. The dual of an arc
is an arc of rank $n-k$. Indeed, a nonzero combination of the
dual rows vanishing on $n-k$ positions would give a dependence
among at most $k$ original columns.

In odd characteristic, Ball~\cite[Theorem~1.7]{Ball} proved the
bound for $k\le p$, settling the prime-field case. Ball and
De Beule~\cite[Theorem~5.2]{BDB} extended this range to
$k\le 2p-2$ over proper extension fields. Chowdhury~\cite{Chowdhury}
and Ball~\cite{BallExt} studied inclusion matrices weighted by
determinants. Using matching relations,
Fan~\cite[Theorems~1.1 and~4.4]{Fan} proved a full-row-rank
criterion for Chowdhury's matrices and obtained the bound for
\[
 \min\{k,q+2-k\}\le
 \left\lfloor\frac{(p-2)q+6p-10}{2p-3}\right\rfloor .
\]
Chen, Huang and Zhang~\cite[Theorem~1.1]{CHZ} gave a proof for
all dimensions when $p\ge5$. For $p=3$ and $q=3m$, the floor
in the display is $m+2$. The dimensions outside Fan's
Theorem~1.1 are therefore $m+3\le k\le 2m-1$. Some of these
cases were known from other work. For instance, all dimensions
for $q=27$ were already covered~\cite[p.~734]{Ball}.

In characteristic two, Kumar~\cite{Kumar} and, independently,
Chen and Huang~\cite[v1, Theorem~1.1]{EvenFirst} gave proofs of
the conjecture in all dimensions. For $4\le k\le q/2+1$, projection from the span
of $k-3$ points of a putative arc of size $q+2$ gives a planar arc
of size $q+5-k$. Kumar~\cite[Definition~3.2 and Theorem~3.3]{Kumar}
showed that all lifts of this planar arc and its three coordinate
rows lie in a common subspace of dimension at most $k-1$.
Chen and Huang estimated the dimension of the sum of local
subcodes of the dual code. Both arguments use a colon ideal in
three variables and the Hilbert function of an Artinian Gorenstein
algebra~\cite[v1, pp.~2--3]{EvenFirst}.

We give a proof valid in every characteristic. 

\begin{theorem}\label{thm:main}
Let $q$ be a prime power and let $2\le k\le q$. A linear
$[n,k,n-k+1]$ code over $\F_q$ exists if and only if
\[
 k\le n\le
 \begin{cases}
 q+2 & \text{if $q$ is even and $k\in\{3,q-1\}$},\\
 q+1 & \text{otherwise}.
 \end{cases}
\]
\end{theorem}

Write $K=\F_q$ and $m=q/p$. Suppose an
arc of size $q+2$ exists and take the smaller rank $k$ by Gale
duality. We leave ranks two and three to the end of the proof.
For $k\ge4$, let $\ell=q+2-k$ and let $w_i$ be the columns
of a Gale dual. Consider the representations of a vector $y$ as
$\sum_i x_iw_i$.
If all but $\ell+1$ coordinates are set to zero, these representations
form an affine line. In Section~\ref{sec:fibres} we extract a
Laurent coefficient on this line and use partial fractions on
a plane to compare the functionals obtained from different
lines. In Section~\ref{sec:bound} we combine the functionals
to obtain a nonzero Koszul homology class. Its degree forces
\[
                       \ell\le 2m-1 .
\]
Since $\ell\ge(q+2)/2$, this excludes $p\ge5$. For $p=3$ it
recovers Fan's range, leaving $k\ge m+3$ for the smaller rank.
For $p=2$ the inequality holds for every rank under consideration.
Fan~\cite[Sections~2 and~3.3]{Fan} also uses alternating powers
of an inclusion map, with exponents $1$ and $p-1$. Chen, Huang and
Zhang~\cite[Section~4]{CHZ} combine such maps with a Koszul
differential and a filtration by support. Here we keep the
right-hand side $y$ of the affine equations as a variable.
This introduces a second term in the inclusion operator.

For the remaining cases, regard the original columns as linear
forms $V_i$ and take $p$th roots of the entries of the Gale dual
to obtain linear forms $X_i$. The two relations
\[
                \sum_i X_i^p V_i=0,\qquad
                \sum_i X_i V_i^m=0
\]
give an alternating matrix $H_a$ for each label $a$
(Section~\ref{sec:forms}). The entry at $i,j$ is divisible
by $V_iV_j$. In Section~\ref{sec:transfer} we differentiate
$H_a$ along $\ker V_a$ and use the nonnegative integer
$2m-1-\ell$ to choose a coefficient that recovers the restriction
of the derivative to this hyperplane. This gives a contradiction
unless $p=2$ and $k$ is odd.

In that case we restrict the same matrices $H_a$ to intersections
of $k-2$ hyperplanes. In Section~\ref{sec:plane} we use these
restrictions to interpolate the coordinatewise square roots of
the original columns. Taking exterior products gives an alternating
matrix on a projective plane. Each of the $q+5-k$ line equations divides every
Pfaffian of order four. In a suitable basis, for each Pfaffian
the $k-4$ lines indexed by the other basis vectors contribute
a second factor each. The total degree of these factors, counted
with multiplicity, is $q+1$, whereas the Pfaffian has degree $q$. It must therefore
vanish. We then obtain a
nonzero linear form annihilating a spanning set of vectors in $K^k$.

\section{Laurent coefficients on affine fibres}\label{sec:fibres}

Throughout Sections~\ref{sec:fibres}--\ref{sec:plane}, suppose
that an arc over $K=\F_q$ on a label set $\Omega$ exists with
\begin{equation}\label{eq:params}
 n=|\Omega|=q+2=k+\ell,\qquad 4\le k\le\ell,\qquad
 s=k-2,\qquad m=q/p .
\end{equation}
Thus $\ell+s=q=pm$. Denote the columns by $v_i\in K^k$ and
write $V_i(v)=v_i^{\mathsf T}v$. Let $w_i$ be the columns of a
Gale dual in an $\ell$-dimensional space $W$. Then
\begin{equation}\label{eq:gale}
                    \sum_{i\in\Omega} V_i(v)w_i=0 .
\end{equation}
All polynomial identities are formal identities over $K$.
For a vector variable $y$, $K[y]$ denotes the polynomial ring
in its coordinates. For a monomial $M$, $[M]$ denotes extraction
of its coefficient, using the indicated expansion for Laurent
series. An empty product is $1$.

Set
\[
               b=\ell+1,\qquad e=b-s=\ell-k+3 .
\]
We have $e\ge3$, $b+s=q+1$ and $n=b+s+1$. For
$I\subseteq\Omega$ of size $b+r$, $0\le r\le s+1$, consider
the affine fibre
\begin{equation}\label{eq:fibre}
                         \sum_{i\in I} x_iw_i=y
\end{equation}
over a variable vector $y\in W$. Its dimension is $r+1$.
Use the coordinate ring over $K[y]$ obtained by imposing
\eqref{eq:fibre}, filtered by degree in the $x_i$. We construct
$K[y]$-linear functionals $P_I(U)$ on its part of filtered degree
at most $b+1$, depending linearly on $U\in\Sym^r W$.
Write $w_L=\prod_{i\in L}w_i$ in the symmetric algebra and
$x_L=\prod_{i\in L}x_i$.

The required compatibility is easiest to see by freeing one
coordinate $x_i$. Taking its linear coefficient after multiplying
by $x_i$ amounts to setting $x_i=0$. We use this operation in
$r$ free coordinates and a Laurent coefficient in the remaining
one. To make the construction linear in $U$, we will compare
different choices of free coordinates on a plane.

\begin{lemma}\label{lem:fibre}
The functionals can be chosen so that, for every monomial $f$
in the $x_i$ alone of degree $d\le b+1$ and every $U\in\Sym^r W$,
$P_I(U)(f)$ is homogeneous of degree $d-e-r$ in $y$.
A negative degree means that the value is zero. They satisfy
\begin{align}
 P_I(1)(x_D)&\ne0
      &&(|I|=b,\ D\subset I,\ |D|=e),\label{eq:nonzero}\\
 P_J(w_i U)(x_i f)&=-P_{J\setminus\{i\}}(U)(f|_{x_i=0})
      &&(i\in J,\ |J|=b+r+1),\label{eq:delete}
\end{align}
where in~\eqref{eq:delete} we take $0\le r\le s$,
$U\in\Sym^r W$ and $\deg_x f\le b$.
\end{lemma}

\begin{proof}
By $K[y]$-linearity it suffices to work with monomials in
the $x_i$ alone. Fix a volume form on $W$. For every $b$-set
$R$ let $(\gamma_j)_{j\in R}$ be the vector of signed maximal
minors of the columns on $R$. It spans their relation space, all its
entries are nonzero, and changing the order affects only the
common sign.

Choose $L\subset I$ of size $r$ and put $R=I\setminus L$.
Parametrize the fibre by $t_i$ for $i\in L$ and $z$ as follows.
\[
 x_i=t_i\quad(i\in L),\qquad
 x_j=x_j^0(y,t)+\gamma_j z\quad(j\in R),
\]
where $x^0$ is any linear solution on $R$ after the $t_i$
have been fixed. Write $t_L=\prod_{i\in L}t_i$ and expand at
$z=\infty$. We prescribe
\begin{equation}\label{eq:residue}
 P_I(w_L)(f)=(-1)^r[t_L z^{-1}]
            \frac{z^q f(x)}{\prod_{j\in R}x_j^2}.
\end{equation}
The squared factors allow us to extract a linear coefficient
as a simple-pole coefficient below. The weight $z^q$ makes
the degree in $y$ equal to $q+d-2b+1-r=d-e-r$ on a monomial
of degree $d$. The coefficients are polynomials, since every
leading coefficient $\gamma_j$ is a unit. For $r=0$ and $d=e$
only the leading terms contribute, giving
\[
                  P_I(1)(x_D)=
        \frac{\prod_{j\in D}\gamma_j}{\prod_{j\in I}\gamma_j^2}.
\]

Changing the section translates $z$ by a linear form $h$ in
$y,t$. Translation preserves the coefficient of $z^{-1}$,
as one sees on Laurent monomials. Replacing $z^q$ by
$(z+h)^q=z^q+h^q$ has no effect either, since the degree at
infinity of $f/\prod_{j\in R}x_j^2$ is at most $1-b<-1$.
Reversing the sign of the direction gives the factor
$(-1)^{q+1}=1$ in $K$. The formula respects the affine
equations by construction.

We must show that~\eqref{eq:residue} extends linearly to $\Sym^r W$.
For $r=0$ this is immediate. Suppose $r>0$.
In an $\ell$-space, the squarefree products of degree $r$
on $\ell+r-1$ arc columns form a basis of $\Sym^r W$.
A covector vanishing on the complementary $\ell-1$ columns
singles out each product, and the dimensions agree. It
therefore suffices to check the relations on products with
$r-1$ common factors. Indeed, fix such a basis of products.
In any other product expand a factor outside the chosen labels
in $\ell$ chosen columns avoiding the other $r-1$ factors,
and repeat.

Fix $A\subset I$ with $|A|=r-1$ and put $J=I\setminus A$.
On these $\ell+2$ columns take a basis $(a_j),(a_j b_j)$
of the relations with all $a_j\ne0$ and all $b_j$ distinct.
This is possible by duality, since $\ell+2\le q$ and the first
row can avoid the forbidden directions. We may normalize it so
that on $R=J\setminus\{i\}$ the signed minors are, up to sign,
\[
                       \gamma_j=a_i a_j(b_j-b_i).
\]
Indeed the alternating matrix of signed complementary minors
on $J$ has rows in the relation space by cofactor expansion.
It is a nonzero multiple of the exterior product of the two
basis rows. Rescale the second row to absorb the multiplier.

Set $x_h=t_h$ for $h\in A$. Parametrize the remaining plane by
\[
 x_j=a_j(u+b_j \xi+d_j),\qquad u_j=-b_j \xi-d_j
 \qquad (j\in J),
\]
where the $d_j$ are linear in $y$ and the $t_h$ for $h\in A$. As a rational function of $u$ put
\[
       H=\frac{f(x)}{\prod_{j\in J}x_j^2},\qquad
       R_i=[(u-u_i)^{-1}]H .
\]
The poles are distinct over the rational function field in $\xi$.
Their pairwise differences have constant nonzero leading coefficients
in $\xi$, so the expansions at infinity have polynomial coefficients
in $y$ and the $t_h$.
Taking $L=A\cup\{i\}$ in~\eqref{eq:residue} amounts to setting
$u=u_i+t_i/a_i$ and $\xi=a_i z$. The factors $x_j$ for $j\ne i$ have nonzero leading
coefficients in $\xi$ independent of $t_i$, so we can extract
$[t_i]$ before expanding at infinity. Since $x_i=t_i$ and
$u-u_i=t_i/a_i$, we have $[t_i](x_i^2H)=a_iR_i$.
For any Laurent series $G$ at infinity,
\[
 [z^{-1}]z^q G(a_i z)=a_i^{-q-1}[\xi^{-1}]\xi^qG(\xi).
\]
Combining the two factors and using $a_i^q=a_i$ gives
\begin{equation}\label{eq:resline}
      a_i P_I(w_Aw_i)(f)=(-1)^r[t_A \xi^{-1}]\,\xi^q R_i .
\end{equation}

By partial fractions, $\sum_i R_i=[u^{-1}]H=0$ at infinity
since $\deg_u H\le b+1-2(b+1)<-1$. Similarly
\[
             \sum_i u_i^q R_i=[u^{-1}]\,u^q H
\]
is a polynomial in $\xi$. Indeed $u^q-u_i^q=(u-u_i)^q$ kills
the pole at $u_i$, and the denominator of $H$ has constant
leading coefficient in $u$. Each $R_i$ has degree at most
$-b$ at $\xi=\infty$. To see this, put $u=u_i+t$ and take the
linear coefficient in $t$ of $f/\prod_{j\ne i}x_j^2$, divided
by $a_i^2$. All $b$ remaining denominators have nonzero slopes
in $\xi$ before squaring. Taking the linear coefficient lowers
the degree bound $b+1-2b$ by one.
Since $u_i^q=-b_i \xi^q-d_i^q$, we obtain
\[
        [\xi^{-1}]\sum_i \xi^q R_i=
        [\xi^{-1}]\sum_i b_i \xi^q R_i=0 .
\]
By~\eqref{eq:resline} these are precisely the two required
relations after taking $[t_A]$. This proves linearity.

Returning to the notation of~\eqref{eq:delete}, take $U=w_L$ with
$L\subset J\setminus\{i\}$. Use the same remaining line on
both sides. The factor $x_i=t_i$ changes extraction of the
linear coefficient into evaluation at $t_i=0$, and the sign
changes because the number of free $t$ variables increases
by one. The basis property proves the general identity.
\end{proof}

For $J,r,U,f$ as in~\eqref{eq:delete}, summing over $i\in J$
and using~\eqref{eq:fibre}
now gives
\begin{equation}\label{eq:sum}
 \sum_{i\in J}P_{J\setminus\{i\}}(U)(f|_{x_i=0})
                 + P_J(yU)(f)=0.
\end{equation}
Here we extend the first argument by $K[y]$-linearity.
If $J=\Omega$, then $r=s$. For each $w\in W$,
$P_\Omega(wU)(f)=0$ because $\deg_x f\le b$ and
$b-e-(s+1)=-1$. Expanding $y$ in a basis shows that the last
term in~\eqref{eq:sum} vanishes.

\section{A bound on the dual rank}\label{sec:bound}

In this section we use the compatibility relation~\eqref{eq:sum}
to bound the rank of the Gale dual.

\begin{proposition}\label{prop:range}
Under~\eqref{eq:params} we must have
\[
                   m+1\le\ell\le 2m-1,\qquad p\le3 .
\]
\end{proposition}

We combine the functionals of Lemma~\ref{lem:fibre} into a
single functional $\Lambda$.
The affine equations and the deletion identity give two
operators whose images it kills. Starting from a monomial
on which $\Lambda$ is nonzero, we try to solve a sequence
of equations involving these operators. A failure to solve
one of them will give the bound on $\ell$.

Choose a basis $u_1,\ldots,u_\ell$ of $W$ and write
$y=\sum_\nu y_\nu u_\nu$. Regard the $u_\nu$ also as generators
of $\Sym W$. Work in the commutative ring
\[
 \mathcal R=K[x_i,z_i\ (i\in\Omega), u_1,\ldots,u_\ell,y_1,\ldots,y_\ell]/
        (z_i^2,z_ix_i,y_\nu^p:i\in\Omega,\ 1\le\nu\le\ell).
\]
A monomial $z_J=\prod_{i\in J}z_i$ records the coordinates
set to zero. The truncation in $y$ is invariant under changes
of basis by Frobenius. Write
\[
 d=(p-1)\ell,\quad \omega=\prod_{\nu=1}^\ell y_\nu^{p-1},
 \qquad \theta=\sum_i z_i+\sum_\nu u_\nu y_\nu,\qquad
 L=\sum_i x_iw_i-y .
\]
Here $\theta\in\mathcal R$ uses the symmetric algebra
generators, whereas $L\in\mathcal R\otimes_K W$ uses the
vectors in $W$. We have $\theta^p=0$. The Koszul differential
$\partial$ on $\mathcal R\otimes_K\bigwedge W^*$ is contraction
with $L$.
Thus $\partial\lambda=\lambda(L)$ for $\lambda\in W^*$ and
$\partial$ is a signed derivation on exterior products.
It squares to zero and commutes with multiplication by $\theta$.

In exterior degree $v$ let $M_a^v$ be spanned by products
of an exterior basis element and a monomial
\begin{equation}\label{eq:mono}
 z_J U g(y) f(x),\qquad
 \begin{array}{ll}
  \deg U=r,& |J|=a-r,\\
  \deg g=d-h+r,&\deg f=e+h-v,
 \end{array}\qquad 0\le r\le h\le s ,
\end{equation}
where $U$ uses the $u_\nu$ and $f$ uses labels in
$I=\Omega\setminus J$. Negative degrees mean zero.
The index $a$ counts deleted labels and factors of $U$ together.
The index $h$ bounds the degree in the fibre coordinates, since
$\deg f+v=e+h\le b$. With these choices
\[
 \theta:M_a^v\longrightarrow M_{a+1}^v,\qquad
 \partial:M_a^v\longrightarrow M_a^{v-1}.
\]
Indeed, multiplication by $u_\nu y_\nu$ increases $r$ by
one and vanishes at $h=r$. The $y$ part of $\partial$
decreases $h$ by one and also vanishes at $h=r$.

On $M_{s+1}^0$ we have $|I|=b+r$ and $\deg f\le b$.
The degree rule in Lemma~\ref{lem:fibre} makes
$g(y)P_I(U)(f)$ homogeneous of degree $d$. Put
\[
            \Lambda(z_J U g f)=[\omega]\,g(y)P_I(U)(f).
\]
We reduce modulo the $y_\nu^p$ before taking the coefficient.
This is well defined by $K[y]$-linearity, since every term in
the truncation ideal stays in that ideal. In evaluating
$\Lambda(\partial M_{s+1}^1)$, the terms $x_iw_i$ with $i\in J$
disappear by $z_i x_i=0$, and the affine equation
on $I$ gives zero by~\eqref{eq:fibre}.
For a monomial of $M_s^0$, the complement of $J$ has size
$b+r+1$. Terms with $i\in J$ disappear by $z_i^2=0$.
For $i\notin J$, multiplying by $z_i$ deletes $i$ and replaces
$f$ by $f|_{x_i=0}$, since $z_i x_i=0$. The other summand
$\sum_\nu u_\nu y_\nu$ of $\theta$ inserts $y$ into $U$.
Hence~\eqref{eq:sum} gives $\Lambda(\theta M_s^0)=0$.
Thus if $|C|=s+1$, $D\subset\Omega\setminus C$ and $|D|=e$,
then by~\eqref{eq:nonzero}
\begin{equation}\label{eq:obstruct}
 T_0=z_C x_D\omega\ \in M_{s+1}^0,\qquad
 \Lambda(T_0)\ne0,\qquad
 T_0\notin\theta M_s^0+\partial M_{s+1}^1 .
\end{equation}

Since $\theta^p=0$, we alternate multiplication by $\theta$
and by $\theta^{p-1}$. Put $t_v=1$ for even $v$ and $t_v=p-1$
for odd $v$. Starting with $a_0=s+1$, set
$a_{v+1}=a_v+t_{v+1}$. Since $a_{2i}=a_0+pi$ and
$a_{2i+1}=a_0+pi+p-1$, we have
\begin{equation}\label{eq:steps}
        2a_v-t_v=n-e+pv,\qquad
        a_{v+1}-a_0\ge p(v+1)/2 .
\end{equation}
We seek $T_v\in M_{a_v}^v$ extending~\eqref{eq:obstruct} with
\begin{equation}\label{eq:cycle}
        \theta^{t_{v+1}}T_v+\partial T_{v+1}=0
                 \qquad(0\le v\le\ell),\qquad T_{\ell+1}=0 .
\end{equation}
For $v=0$ every element of exterior degree zero is a
$\partial$-cycle. For $v\ge1$, the preceding equation and
$t_v+t_{v+1}=p$ give
$\partial(\theta^{t_{v+1}}T_v)=-\theta^pT_{v-1}=0$. To show that the sequence must stop,
we first record the exactness property of the powers of $\theta$
that we need.

\begin{lemma}\label{lem:chains}
Let
\[
     A=K[Z_1,\ldots,Z_N]/(Z_i^{c_i+1}:1\le i\le N),\qquad
     0\le c_i<p,\qquad c=\sum_i c_i,\qquad l=\sum_i Z_i .
\]
For $1\le t<p$ one has
\[
            \ker(l^t:A_a\longrightarrow A_{a+t})
                        =l^{p-t} A_{a-p+t}
\]
if $2a\ge c+p-t$ or some $c_i=p-1$. Negative degrees mean zero.
\end{lemma}

\begin{proof}
A graded string for multiplication by $l$ consists of
a homogeneous generator and its successive nonzero multiples
by $l$ up to the last one.
Since $l^p=0$, all strings have length at most $p$. If $c_i=p-1$,
use $l$ in place of $Z_i$. The relation $Z_i^p=0$ becomes
$l^p=0$ since the other variables have zero $p$th powers.
Each monomial in those variables starts a string of length $p$.

We claim that $A$ is a direct sum of strings of length $p$ and
strings with first and last degrees adding to $c$. Recall that
a graded string decomposition for a nilpotent map $L$ of degree
one can be obtained by choosing a homogeneous $v$ generating
a longest string of length $r$. Choose a functional $\phi$ supported
in the degree of $L^{r-1}v$ with $\phi(L^{r-1}v)=1$. Then
\[
           w\longmapsto\sum_{i=0}^{r-1}
                    \phi(L^{r-1-i}w)L^iv
\]
is a graded retraction commuting with $L$, since $L^r=0$.
Continue on its kernel.

First consider $K[x,y]/(x^u,y^v)$ with $1\le u\le v\le p$,
$L$ multiplication by $x+y$ and $c'=u+v-2$. The quotient by
$x+y$ is $K[x]/(x^u)$, so each string begins in a degree $i\le u-1$.
Each ends in a degree $j\ge v-1$. In fact the coefficient pairing at
$x^{u-1}y^{v-1}$ is perfect in complementary degrees, and
$\ker L$ is the orthogonal complement of the image of $L$.
In particular $|i+j-c'|\le u-1<p$.

The operator
\[
          D=x\partial_x^2-(u-1)\partial_x+
                      y\partial_y^2-(v-1)\partial_y
\]
descends to the quotient, since the coefficient lowering $x^u$
or $y^v$ is zero. Its commutator $DL-LD$ acts on degree $a$
as $2a-c'$. Project onto a string along the others. The projection
commutes with $L$, so the trace of the projected commutator on
that string is zero. Hence
\[
             (j-i+1)(i+j-c')=0\quad\text{in }K.
\]
Unless the length is $p$, the strict bound above gives $i+j=c'$.

Now tensor the strings for the first $N-1$ variables with the
last factor. Each summand is the two-variable calculation up to
a shift. A string of length $p$ yields only strings of length $p$,
by the change of variables in the first paragraph. For a string
with endpoint sum $\sum_{i<N}c_i$, the two-variable calculation
adds $c_N$ to that sum for all output strings of length below $p$.
Induction proves the claim.

The asserted identity holds in all degrees on a string of length $p$.
On a shorter string with endpoints $i,j$ containing $a$, the degree
assumption gives $a-i\ge 2a-i-j\ge p-t$. Thus the vector in degree
$a$ is in the image of $l^{p-t}$. The reverse inclusion always
holds by $l^p=0$.
\end{proof}

\begin{lemma}\label{lem:exact}
Every sequence satisfying~\eqref{eq:cycle} with
$T_v\in M_{a_v}^v$ has the form
\begin{equation}\label{eq:boundary}
                T_v=\theta^{t_v}H_v-\partial H_{v+1},
                          \qquad H_{\ell+1}=0,
\end{equation}
for some $H_v\in M_{a_v-t_v}^v$.
\end{lemma}

\begin{proof}
A right side of \eqref{eq:boundary} satisfies \eqref{eq:cycle},
since $t_v+t_{v+1}=p$ and $\theta^p=\partial^2=0$.
We can therefore subtract such expressions successively. Start
at the largest remaining $h$ of \eqref{eq:mono}, and there with
the smallest support size $z$ of $f$ in the $x$-variables.
Multiplication by $\theta$ preserves both $h$ and the support.
In $\partial$, the part involving $y$ decreases $h$, and the part
involving $x$ can only enlarge the support or preserve it.

Fix a support $S$ of size $z$ and remove one copy of $x_S$
from each basis monomial. The
support-preserving part of the differential on the remaining
$x$ and exterior factors is contraction with $\sum_{i\in S}x_i w_i$
on
\[
                   K[x_i:i\in S]_{e+h-z-v}\otimes\bigwedge^v W^* .
\]
It has homology only at $v=e+h-z$. For $z\le\ell$ this follows by
independence of the columns on $S$. In adapted coordinates
each variable $x_i$ gives two-term isomorphisms from $x_i^j$
with its exterior factor to $x_i^{j+1}$ without it. Only the
constant without that factor survives in homology, so the
remaining polynomial degree is zero. If $z>\ell$, then $z=e+h=b$
and the assertion is immediate.

Split this complex of vector spaces into two-term isomorphisms and
homology representatives by choosing complements to cycles and
boundaries. The splitting is independent of the other factors, on
which $\theta$ acts. For a pair in degrees $v+1,v$ on which the induced
differential $\partial_0$ is an isomorphism, set
$H_{v+1}=-\partial_0^{-1}T_v$ on this pair and set its
$H_v$ component to zero. The index is correct because
$a_{v+1}-t_{v+1}=a_v$. Projecting~\eqref{eq:cycle} onto
the lower member gives
$\partial_0 T_{v+1}=-\theta^{t_{v+1}}T_v$.
Since $\partial_0^{-1}$ acts on separate factors from $\theta$,
we obtain $T_{v+1}=\theta^{t_{v+1}}H_{v+1}$ on the upper member.
This proves~\eqref{eq:boundary} on the pair at the current level.

It remains to treat the homology component at $v=e+h-z$.
There $\theta^{t_{v+1}}T_v=0$. Fix the integers
\[
        \beta_\nu=p-1-\deg_{y_\nu} g+\deg_{u_\nu} U
                     \qquad(1\le\nu\le\ell).
\]
They are preserved by $\theta$, are nonnegative and sum to $h$.
On the resulting monomials multiplication by $\theta$ is multiplication
by a sum of variables as in Lemma~\ref{lem:chains}.
Indeed the $z_i$ outside $S$ give $n-z$ variables of square zero,
while the $z_i$ on $S$ act by zero. For fixed $\beta_\nu$, the exponent
of $u_\nu$ ranges from $\max(0,\beta_\nu-p+1)$ to $\beta_\nu$.
Multiplication by $u_\nu y_\nu$ advances it by one until the top,
giving a variable with upper bound $\min(\beta_\nu,p-1)$ after
a degree shift.

If any $\beta_\nu\ge p-1$, exactness holds in every degree.
Otherwise there is no shift, the degree of $T_v$ is $a_v$,
and the sum of the bounds is $n-z+h$. By \eqref{eq:steps},
\[
            2a_v-t_v=n-z+h+(p-1)v\ge n-z+h .
\]
Lemma~\ref{lem:chains} for $t=t_{v+1}$
therefore gives $T_v=\theta^{t_v}H_v$ on this component.
Restoring $x_S$ and subtracting the full expression
\eqref{eq:boundary} affects only later components in the chosen
order. There are finitely many components, so the lemma follows.
\end{proof}

\begin{proof}[Proof of Proposition~\ref{prop:range}]
By Lemma~\ref{lem:exact} a full sequence~\eqref{eq:cycle}
starting with~\eqref{eq:obstruct} would express $T_0$ as
$\theta H_0-\partial H_1$, which $\Lambda$ kills.
The first step, however, is always possible. Every term of
$\theta^{p-1}T_0$ is a scalar multiple of $z_J x_D\omega$
with $D\cap J=\varnothing$, since the $y_\nu$ kill $\omega$.
There are $b-p+1\le\ell$ columns outside $J$ if a term survives.
Choose $i\in D$ and a covector $\lambda$ equal to one on
$w_i$ and zero on the other columns outside $J$. Then
\[
       \partial\big(z_J x_{D\setminus\{i\}}\omega\otimes\lambda\big)
                       =z_J x_D\omega .
\]
This gives $T_1$ by taking the negative of the corresponding sum.

Consequently for some $1\le v\le\ell$ a $\partial$-cycle in
$M_{a_{v+1}}^v$ is not a boundary. We determine what such a
class costs in polynomial degree.

The differential preserves $z_J$ and $U$ in~\eqref{eq:mono}.
Fix a summand with these two factors in which the class is nonzero. Put $I=\Omega\setminus J$ and $b'=|I|$.
After factoring out $z_J U$, the coefficients are polynomials
in the variables $(x_i)_{i\in I}$ and $y_1,\ldots,y_\ell$, with
$y$-degree at least $d-s+r$ and $y_\nu^p=0$. Their total degree
plus exterior degree is $d+e+r$. Conversely these conditions
recover~\eqref{eq:mono}, since $h=d+r-\deg_y g$ and
$\deg_y g\le d$. Thus they describe the whole summand.
We may now change basis in $W$,
transforming $y$, the columns and the exterior factors together.
We may also make invertible linear changes among the $x_i$
for $i\in I$ and add linear forms in $y$ to them.
These substitutions and their inverses preserve total degree
and cannot decrease the lower bound on $y$-degree.

If $b'\ge\ell$, the coordinates of $\sum_{i\in I}x_i w_i$
are independent linear forms. Taking them as the first $\ell$
variables and translating by $y$, we see that the differential
is the Koszul differential on $\ell$ polynomial variables.
Its homology in positive degree vanishes by the splitting
in the proof of Lemma~\ref{lem:exact}, which respects both
degree conditions. Hence $b'<\ell$.

Choose a basis beginning with the columns on $I$.
Translation in $x_I$ reduces the sequence to $b'$ polynomial
variables followed by the negatives of the remaining $\ell-b'$
coordinates of $y$. Splitting off the two-term isomorphisms for the
polynomial variables leaves $x$-degree zero and no exterior factors
in those directions. This splitting is valid in the full complex,
since the other variables act on separate factors with the usual
exterior signs. On the remaining complex the polynomial degree in $x$ is
zero, so in exterior degree $j$ the $y$-degree is $d+e+r-j$.
For $j=v+1$ this is at least $d-s+r$, since
$v\le\ell=e+s-1$. The same inequality holds at $j=v$ and $j=v-1$.
Thus removing the lower bound on $y$-degree changes neither
cycles nor boundaries at $v$. We still impose $y_\nu^p=0$.

The first $b'$ coordinates of $y$ now occur only as coefficients.
For each of the other $\ell-b'$ coordinates, multiplication by
$-y_\nu$ on $K[y_\nu]/(y_\nu^p)$ leaves the class of $1$ in
exterior degree zero and that of $y_\nu^{p-1}$ with its exterior
factor in degree one. The splitting into these classes and
two-term isomorphisms respects total degree plus exterior degree.
Tensoring the splittings gives $v\le\ell-b'$ and forces exponent
zero on $\ell-b'-v$ of the last $\ell-b'$ coordinates in each
resulting basis representative.
Since $d$ is the top degree, we obtain
\begin{equation}\label{eq:cost}
     v-e-r=d-\deg g\ \ge\ (p-1)(\ell-b'-v)\ \ge\ 0 .
\end{equation}
Put $\rho=a_{v+1}-a_0$. Then $b'=b-\rho+r$, so
$\ell-b'-v=\rho-1-r-v$. Substitution in~\eqref{eq:cost},
together with~\eqref{eq:steps}, gives
\[
 \frac{p(v+1)}2\le\rho\le
 1+v+r+\frac{v-e-r}{p-1}\le 1+2v-e .
\]
The last inequality uses $v-e-r\ge0$ and $p-1\ge1$.
Rearranging yields $(4-p)v\ge 2e+p-2>0$, hence $p<4$.
Since $v\le\ell$ and $e=2\ell-pm+1$, we obtain
\[
       0\le (4-p)\ell-2e-p+2=p(2m-1-\ell).
\]
Finally $\ell\ge(q+2)/2=pm/2+1\ge m+1$.
\end{proof}

\section{Two Frobenius identities and a common two-form}\label{sec:forms}

By Proposition~\ref{prop:range}, $4\le\ell\le2m-1$, so
$m\ge3$. Thus $p\mid m$ because $m$ is a power of $p$.
Use a superscript $[d]$ for coordinatewise $d$th powers
in the chosen basis or its dual. If $w_i=\sum_\nu w_{\nu i}u_\nu$,
define, for $x\in W^*$,
\[
 X_i(x)=\sum_\nu w_{\nu i}^m x(u_\nu).
\]
Since $pm=q$, we have $X_i(x)^p=x^{[p]}(w_i)$.
The automorphism $c\mapsto c^m$ of $K$ preserves nonvanishing
of minors, so the $X_i$ form an arc of rank $\ell$.
The Gale relation~\eqref{eq:gale} gives
\begin{equation}\label{eq:orth}
      \sum_i X_i^p V_i(v)=0,\qquad \sum_i X_i V_i(v)^m=0 .
\end{equation}
For the second identity, replace $v$ by $v^{[q]}$ in the first
and take $p$th roots, using $V_i(v^{[q]})=V_i(v)^q$.

Fix a label $a$, write $E=\Omega\setminus\{a\}$ and put
$\tau=V_a$. On eliminating the summand at $a$ between the two
identities, we obtain
\[
  \sum_{i\in E}X_i V_i(v)
    \big(X_i^{p-1}\tau(v)^{m-1}-X_a^{p-1}V_i(v)^{m-1}\big)=0.
\]
We will express this relation as a sum of relations on pairs.
Keeping the factors $V_i(v)$ will let us use the same identity
both on a hyperplane and on a two-dimensional intersection.

On any set of labels use exterior generators $\ket i$ in a
fixed order. Denote left multiplication by $\ket i$ by $\eps_i$
and contraction by the dual vector by $\partial_i$. Thus
$\partial_i\eps_j+\eps_j\partial_i=\delta_{ij}$. We identify
a two-form with its alternating matrix of coefficients,
so contraction by $\sum_i X_i\partial_i$ gives the row
with $j$th entry $\sum_i X_i H_{ij}$.

\begin{proposition}\label{prop:common}
For each $a$ there is a two-form $H_a(x,v)$ on $E$, homogeneous
of degrees $p-2$ in $x$ and $m$ in $v$, such that
\begin{align}
 (H_a)_{ij}&\in\big(V_i(v)V_j(v)\big),\label{eq:div}\\
 \Delta H_a&=\tau(v)^{m-1}\sum_{i\in E} X_i^{p-1}V_i(v)\ket i
                -X_a^{p-1}\sum_{i\in E} V_i(v)^m\ket i ,
       \qquad \Delta=\sum_{i\in E}X_i\partial_i .
 \label{eq:common}
\end{align}
\end{proposition}

To prove Proposition~\ref{prop:common}, we need an exactness
lemma for products of linear forms. We will use it again in
Section~\ref{sec:transfer}.
On a label set $T$ let $X_i,B_i$ be linear forms in two
disjoint sets of $R,S$ variables respectively, with $R,S\ge1$.
Every subfamily of at most $R$ first forms is independent,
and likewise for $S$ second forms. Extra variables can be
carried as coefficients. If $R\ge2$, we may remove a label and set its first
form to zero, reducing the first dimension by one. Independence
in the quotient follows by adjoining the removed form before
testing independence. The same argument works in the second
group when $S\ge2$.

Put
\[
          D_B=\sum_{i\in T}X_i B_i\partial_i .
\]
We call a form closed if it is killed by the differential
and a boundary if it lies in its image. In the abstract lemmas on $D_B$ we write $(t,x,y)$ for three
integers, the exterior degree and the degrees in the first and
second groups of variables, respectively. Extra variables do
not count towards these degrees. Components of negative degree
are zero.

\begin{lemma}\label{lem:positive}
If $t\ge1$ and $|T|\le R+S+t-2$, then every $D_B$-closed
form of degree $(t,x,y)$ with $x,y>0$ is a boundary.
\end{lemma}

\begin{proof}
We first prove two ideal identities. If $H\subseteq T$, $N=|H|$
and $0\le l\le N$, $l<R$, then
\begin{equation}\label{eq:star}
 \bigcap_{\substack{J\subseteq H\\ |J|=l}}(X_j:j\in J)
 =\left(\prod_{i\in I}X_i\ \bigg|\ I\subseteq H,\ |I|=N-l+1\right).
\end{equation}
Each product on the right meets every $J$ on the left.
For the reverse inclusion use induction on $N$. If $l=0$ both
ideals are zero. Otherwise choose $u\in H$ and work modulo
$X_u$. Applying induction to the sets containing $u$ with
parameters $N-1,l-1,R-1$, subtract multiples of the indicated
products avoiding $u$ to leave $X_u G$. If $N=l$ we are done.
If $N>l$, for each $J$ avoiding $u$ the linear prime on the left
does not contain $X_u$, so it contains $G$. Use induction with
parameters $N-1,l,R$ and multiply back by $X_u$.

Put $I_H=(X_iB_i:i\in H)$ and
$P(A,C)=(X_i:i\in A)+(B_i:i\in C)$. We claim that for $N\le R+S-2$,
\begin{equation}\label{eq:mix}
                 I_H=\bigcap_{A\subseteq H}P(A,H\setminus A).
\end{equation}
Only inclusion in $I_H$ needs proof. Use induction on $N$ with
the empty set as base case. For $R=1$ the two extreme ideals
already intersect in $I_H$, since their variables are disjoint.
The same holds for $S=1$. Thus assume $R,S\ge2$.

Take $u\in H$, $J=H\setminus\{u\}$ and an element $F$ of the
intersection. Reducing modulo $X_u$ and using the sets $A$
containing $u$ gives $F=F_0+X_uG$ with $F_0\in I_J$ by induction.
Indeed $N-1\le (R-1)+S-2$, and the remaining first forms
retain the independence property modulo $X_u$.
For $A\subseteq J$ of size less than $R$, cancel $X_u$ in the
prime $P(A,H\setminus A)$ to see that $G$ belongs to it.
Let $G_0$ be obtained by setting all first variables to zero.
Then $G_0\in (B_i:i\in H\setminus A)$ for these $A$. Hence
$G-G_0\in P(A,H\setminus A)$ for every $A\subseteq J$,
since $|A|\ge R$ gives the whole first set of variables.
Modulo $B_u$ these are precisely the conditions of the
intersection on $J$, with dimensions $R,S-1$. Since
$N-1\le R+(S-1)-2$, induction gives $G-G_0\in I_J+(B_u)$.
Multiplying by $X_u$ gives $X_u(G-G_0)\in I_H$.

It remains to show $X_uG_0\in I_H$. If $|J|<R$, take $A=J$
to see that $B_u$ divides $G_0$. Otherwise take all $A$ of
size $R-1$. In the second set of variables modulo $B_u$,
apply \eqref{eq:star} with $l=N-R\le S-2$ to the forms on $J$.
It expresses $G_0$ modulo $B_u$ in the ideal of products of $R$
distinct $B_i$ from $J$. The corresponding $R$ first forms
span, so $X_u$ times each product lies in $I_J$. This proves
\eqref{eq:mix}.

We now argue by induction on $|T|$, for all $t$ at once.
In exterior degree one, fix $i\in T$ and put $H=T\setminus\{i\}$.
Closedness gives $X_iB_i f_i\in I_H$. In each prime in
\eqref{eq:mix} we can cancel $X_iB_i$ when both families in
that prime have size below their respective dimensions.
If one spans, $f_i$ itself belongs to the prime by its positive
degree in that set of variables. Thus
$f_i=\sum_{j\in H}X_jB_jg_j$. Subtract the boundary of
$\sum_{j\in H}g_j\ket j\wedge\ket i$ and continue on $H$.
For $t\ge2$, fix $i\in T$ and $H=T\setminus\{i\}$. Then $\partial_i f$ is closed on $H$ and satisfies the
size bound at $t-1$. Write $\partial_i f=D_Bg$ on $H$ by induction.
Then $f+D_B(\eps_i g)$ is closed with no $i$ component.
Another application of induction finishes the proof. In each
step one may take the required homogeneous components.
\end{proof}

\begin{proof}[Proof of Proposition~\ref{prop:common}]
Use $T=E$ and $B_i=V_i(v)$, so $|T|=\ell+k-1$.
The one-form with entries
$X_i^{p-1}\tau(v)^{m-1}-X_a^{p-1}V_i(v)^{m-1}$
is $D_V$-closed by elimination of the $a$th summand above.
Its two polynomial degrees $p-1,m-1$ are positive. By
Lemma~\ref{lem:positive} it equals $D_V U$ for a two-form $U$
of degrees $(2,p-2,m-2)$. Taking
$(H_a)_{ij}=V_i(v)V_j(v)U_{ij}$ gives both assertions.
\end{proof}

There are two ways of removing the last term of~\eqref{eq:common}.
Differentiation in $v$ kills it since $p\mid m$. In characteristic
two, $H_a$ is independent of $x$. After restriction we can use
a relation among the coordinatewise square roots of the original
columns to cancel the last term, as we show in
Section~\ref{sec:plane}. We first treat differentiation.

\section{Restriction to one hyperplane}\label{sec:transfer}

Keep $a,E,\tau,\Delta$ as in Proposition~\ref{prop:common}.
Let $y$ vary in $\mathcal H=\ker\tau$ and let $v$ vary freely
in $K^k$. Put $L_i=V_i(y)$ and abbreviate $V_i=V_i(v)$ when
there is no ambiguity. The $L_i$ on $E$ are an arc of rank
$s+1$, since adjoining $V_a$ restores independence. Set
\begin{equation}\label{eq:M}
 A=\sum_{i\in E}X_i^{p-1}L_i\ket i,\qquad
 \mathcal M_t=\bigoplus_{\substack{I\subseteq E\\|I|=t}}
       \bigg(\prod_{i\in I}(L_i,V_i)\bigg)\mathbf e_I ,
\end{equation}
where $\mathbf e_I$ is the ordered exterior product on $I$.
Use $A$ also for left exterior multiplication by this one-form.
Both $A$ and $\Delta$ preserve $\mathcal M=\bigoplus_t\mathcal M_t$,
square to zero and anticommute, the last assertion following from
\begin{equation}\label{eq:cubic}
                         \sum_{i\in E}X_i^p L_i=0 .
\end{equation}

Write $D=m-1$. Taking the coefficient of $z$ after replacing
$v$ by $v+zy$ in~\eqref{eq:common} gives
\begin{equation}\label{eq:first}
       F=[z]H_a(x,v+zy)\in\mathcal M_2,\qquad
                  \Delta F=A\tau(v)^D .
\end{equation}
Indeed, $\tau(v+zy)=\tau(v)$ and $(V_i+zL_i)^m=V_i^m+z^mL_i^m$.
The factors in~\eqref{eq:div} give the product of ideals in
\eqref{eq:M}. From now on degrees in $\mathcal M$ are listed
in the order exterior, $x$, $y$, $v$. Thus $\deg F=(2,p-2,1,D)$.

\begin{proposition}\label{prop:last}
Under~\eqref{eq:params}, the only remaining possibility is
$p=2$ and $k$ odd.
\end{proposition}

Suppose $p=3$ or $s$ is even. To contradict~\eqref{eq:first}
we will successively remove the factors of $\tau$ from its
right side. The key is to recover the restriction to $\tau(v)=0$
of a two-form $F$ from one coefficient of $F(x,y,y+zv)$.
The estimates in~\eqref{eq:balance} lead us to the two
consecutive indices $2m-1-\ell$ and $2m-\ell$.
The recovery formula uses $u^{-1}$ in $K$, so we choose
the first of these indices that is nonzero modulo $p$.
We then take the least $h$ with $2h>u$.
\begin{equation}\label{eq:window}
 u_0=2m-1-\ell,\qquad
 u=\begin{cases}u_0& p\nmid u_0,\\
                 u_0+1& p\mid u_0,\end{cases}
 \qquad h=\lfloor u/2\rfloor+1 .
\end{equation}
By Proposition~\ref{prop:range}, $0\le u_0\le m-2$.
For $p=3$, $p\nmid m-2$, so $1\le u\le m-2$. Then $2h\le m-1$
since $m$ is odd, and $s\ge m+1$. For $p=2$ we have $u=s-1$
odd and $2h=s\le m-2$ since $s$ is even and $k\le m+1$.
In either case
\begin{equation}\label{eq:size}
              1\le u<2h\le\min\{m-1,s\},\qquad p\nmid u.
\end{equation}

Define $(\mathcal T F)(x,y,v)=[z^u]F(x,y,y+zv)$.
We usually suppress $x$. The operator
preserves $\mathcal M$ since $V_i(y+zv)=L_i+zV_i$.
It commutes with $\Delta$ and $A$.

\begin{lemma}\label{lem:transfer}
If $F\in\mathcal M_2$ has degree $(2,p-2,1,D)$ and
$\Delta(AF)=0$, then $\mathcal T F\in\Delta\mathcal M_3$.
\end{lemma}

\begin{proof}[Proof of Proposition~\ref{prop:last} from Lemma~\ref{lem:transfer}]
Fix a linear form $w(v)$ independent of $\tau$. By~\eqref{eq:first}
there is a largest $j\in\{0,\ldots,D\}$ for which
\begin{equation}\label{eq:remove}
                   \Delta F=A\tau^{D-j}w^j
\end{equation}
has a solution $F\in\mathcal M_2$ of degree $(2,p-2,1,D)$.
For this solution we have $\Delta(AF)=-A\Delta F=0$.

Use a bar for restriction to $\tau(v)=0$. Now both variables
$y,v$ lie in $\mathcal H$, so every linear substitution on the
pair preserves the restricted products of ideals, also with
polynomial parameters. Put $\kappa=1+u^{-1}\in K$. We claim
\begin{equation}\label{eq:recover}
       [t]\,\overline{\mathcal T F}(v+t y,v+\kappa t y)
                         =(-1)^u\,\overline F(y,v).
\end{equation}
Indeed the left side extracts $[z^u t]$ from
$\overline F(v+t y,(1+z)v+(1+\kappa z)t y)$.
By the two degrees $1,D$, the coefficient of $t$ is
\[
 (1+z)^D\overline F(y,v)+
 (1+\kappa z)(1+z)^{D-1}\big([t]\overline F(v,v+t y)\big).
\]
Modulo $z^m$, the two scalar factors are $(1+z)^{-1}$ and
$(1+\kappa z)(1+z)^{-2}$, since $(1+z)^m=1+z^m$.
As $u<m$, their coefficients at $z^u$ are $(-1)^u$ and
$(-1)^u(u+1-\kappa u)=0$. This proves~\eqref{eq:recover}.

By Lemma~\ref{lem:transfer}, $\mathcal T F$ is a $\Delta$-boundary.
Restriction, the substitution in~\eqref{eq:recover} and extraction
of $[t]$ commute with $\Delta$, and the substitution preserves the
restricted products of ideals. Thus $\overline F$ has a $\Delta$-primitive
in the restricted module. Lift it to $Q\in\mathcal M_3$ by lifting
the polynomial multipliers of the restricted generators
in~\eqref{eq:M}. We may take homogeneous components throughout.

Every entry of $F-\Delta Q$ is divisible by $\tau$. For $i\ne j$
in $E$, the forms $L_i,L_j$ are independent in $y$ and
$V_i,V_j,\tau$ are independent in $v$. In coordinates beginning
with these forms the ideal $(L_i,V_i)(L_j,V_j)$ is generated
by monomials free of $\tau$. Thus
$F-\Delta Q=\tau F'$ with $F'\in\mathcal M_2$.
It follows that $A\tau^{D-j}w^j=\tau\Delta F'$.
Since $A$ is nonzero and independent of $v$, and $\tau$ does
not divide $w$, we have $j<D$. Cancelling $\tau$ shows that
$wF'$ solves~\eqref{eq:remove} with $j+1$ in place of $j$,
a contradiction.
\end{proof}

The case $p=2$ with $s$ odd illustrates why the choice of $u$
matters. For the initial $F$ in~\eqref{eq:first}, Euler's identity in
the second argument of $H_a$ gives, since $p\mid m$,
\[
       F(y,y+zv)=-z\,\frac{d}{dz}H_a(x,y+zv).
\]
Thus the coefficient at the first index $s-1$ vanishes identically.
The second index $s$ would require $2h>s$. In Section~\ref{sec:plane}
we return to $H_a$ before differentiation.

It remains to prove Lemma~\ref{lem:transfer}. We reduce the products of ideals
in~\eqref{eq:M} to individual products of linear forms.
First return to the notation of Lemma~\ref{lem:positive} and
put $\alpha=\sum_{i\in T}X_i^{p-1}\eps_i$.

\begin{lemma}\label{lem:pure}
Suppose $|T|=R+S$.
\begin{enumerate}
\item If $t<R$, every $\alpha$-closed form of exterior degree $t$
belongs to $\im\alpha$.
\item Let $f$ have degree $(t,x,0)$ with $2\le t\le R$ and
$D_B f=0$. Then $f=0$ if either $x<S$ or all three
conditions
\[
 t=R-1,\qquad x=S\le(p-2)(R-1),\qquad \alpha f=0
\]
hold.
\end{enumerate}
\end{lemma}

\begin{proof}
Take $R$ of the first forms as coordinates. On these labels the
complex for $\alpha$ is a tensor product of two-term complexes
$K[X_i]\xrightarrow{X_i^{p-1}}K[X_i]$. Splitting off the isomorphisms
leaves cohomology only at exterior degree $R$. For all labels,
work first with the terms involving the fewest labels outside this
basis. The part of $\alpha$ on the basis kills these terms, and
their exterior degree on the basis is less than $R$. Subtract the
full $\alpha$-image of a primitive and continue with the next number
of outside labels. This proves the first assertion.

For the second, fix a $t$-set $I$ and $i\in I$. Set to zero any
$R+1-t$ of the first forms outside $I$. This number lies
between one and $R-1$. In the equation at $I\setminus\{i\}$
there remain exactly $S$ independent second forms. Their coefficients
do not involve the second variables, so $X_i f_I=0$ in the quotient.
It is a domain in which $X_i\ne0$. By \eqref{eq:star} on
$T\setminus I$, $f_I$ belongs to the ideal of products of $S$
first forms. This proves the assertion for $x<S$.

It remains to treat $t=R-1$ and $x=S\le(p-2)(R-1)$.
The same ideal membership gives
\[
                  f_I=\sum_{c\notin I}a_{I,c}
                         \prod_{j\notin I\cup\{c\}} X_j
\]
with scalar coefficients, allowing extra variables as scalars.
For an $R$-set $J$ divide the coefficient of $\alpha f=0$
on $J$ by $\prod_{j\notin J}X_j$. With the exterior signs
$\sigma_i$ and $J-i=J\setminus\{i\}$, this reads
\[
  \sum_{i\in J}\sigma_i a_{J-i,i}X_i^{p-1}+
  \sum_{c\notin J}\frac{\sum_{i\in J}\sigma_i a_{J-i,c}X_i^p}{X_c}=0.
\]
Since the denominators are pairwise coprime, each divides its
numerator. In coordinates beginning with $X_c$ the numerator
is a linear combination of pure $p$th powers, hence a multiple of
$X_c^p$. We have obtained a linear relation among the $X_i^{p-1}$.

These powers are independent. Fix one label and partition the
other $R+S-1$ labels into $p-1$ sets of size at most $R-1$,
allowing empty sets. For each part choose a vector $v_j$ killing
the forms in it but not the distinguished form. Substitute
$\sum_{j=1}^{p-1}t_jv_j$ into the relation and compare the
coefficient of $t_1\cdots t_{p-1}$. Only the distinguished power
contributes, with nonzero factor $(p-1)!\prod_j X_i(v_j)$ if
its label is $i$. Thus $a_{J-i,i}=0$ for every $J,i$.
Taking $J=I\cup\{c\}$ shows that all $a_{I,c}$ vanish.
\end{proof}

\begin{lemma}\label{lem:ordinary}
Suppose $|T|=R+S$ and $\sum_{i\in T}X_i^pB_i=0$. Let $D_B\alpha f=0$
and $\deg f=(t,x,y)$ with $t\ge1$. Assume one of the following conditions.
\begin{align*}
 &t+2y+1\le R,\qquad x+(p-2)y+p-1<S,\\
 &t+2y+1=R-1,\quad x+(p-2)y+p-1=S\le (p-2)(R-1).
\end{align*}
Then $f=D_B Q+\alpha H$ with homogeneous primitives.
\end{lemma}

\begin{proof}
Here $\alpha^2=D_B^2=0$ and $D_B\alpha=-\alpha D_B$.
Write $f_0=f$ and solve
\[
                D_B f_{i+1}=\alpha f_i \quad(0\le i<y).
\]
The right side is closed and has degree $(t+2i+1,x+(p-2)i+p-1,y-i)$,
so Lemma~\ref{lem:positive} applies. At $i=y$ the form $\alpha f_y$ is killed by both operators
and has degree $(t+2y+1,x+(p-2)y+p-1,0)$. It vanishes by
Lemma~\ref{lem:pure}(2) in both cases. Now $f_y$ belongs to $\im\alpha$ by
Lemma~\ref{lem:pure}(1).
If $f_i=D_B Q_i+\alpha H_i$ for $i\ge1$, then
$\alpha(f_{i-1}+D_B H_i)=0$. The exterior degree is less than
$R$, so Lemma~\ref{lem:pure}(1) gives the same decomposition
for $f_{i-1}$.
This proves the assertion also when $y=0$.
\end{proof}

To apply these lemmas to~\eqref{eq:M}, we filter each product of
ideals according to the number of factors taken from one family.
On a label set $T$ let $B_i,B'_i$ be two families of linear forms
in separate sets of variables. In this paragraph let
$\mathcal M_t$ be the direct sum over $t$-sets $I\subseteq T$ of
$\prod_{i\in I}(B_i,B'_i)\mathbf e_I$, and put
$\Delta=\sum_{i\in T}X_i\partial_i$.
We only use exterior sets $I$ on which $B_i,B'_i$ can be taken as
disjoint pairs of coordinates. In
$\mathcal M_t$ let $\mathcal F_l(B)$ consist of forms whose
coefficient at $I$ belongs to $(B_i:i\in J)$ for every
$(l+1)$-subset $J\subseteq I$. Thus $\mathcal F_{-1}=0$ and
$\mathcal F_t=\mathcal M_t$. A form of degree
$d$ in the $B'$ variables belongs to $\mathcal F_d(B)$, because
every product of the generators must use at least $t-d$ of the $B_i$.

At level $l$, that is, modulo $\mathcal F_{l-1}(B)$, take one
value for each $l$-set $J$. In a coefficient at $I=H\sqcup J$,
move the exterior factors on $J$ to the right, with the exterior
sign, and delete them. Set $B_i=0$ for $i\in J$ and divide by
\begin{equation}\label{eq:division}
                   \prod_{i\in J}B'_i\prod_{i\in H}B_i .
\end{equation}
The first factors come from the product of ideals and the second from the
level condition on $J\cup\{i\}$ for $i\in H$. The factors are
distinct coordinate variables, so they divide simultaneously.
The resulting coefficients define an exterior $(t-l)$-form on
$T\setminus J$ over the
quotient by $(B_i:i\in J)$. All the values vanish precisely on
$\mathcal F_{l-1}(B)$. To prescribe the values independently,
choose representatives, multiply by \eqref{eq:division} and
restore $J$ on the right. This lift belongs to $\mathcal F_l(B)$
and has zero value at every other $l$-set. All operations respect
homogeneity.

The operator $\Delta$ preserves the filtration. Indeed, the
condition for each subset of the output support already holds on
the larger input support. For the value at $J$, only contractions
outside $J$ contribute. A contraction at $i$ leaves the additional
factor $B_i$ in~\eqref{eq:division}, and its sign is the contraction sign
on the first block in $\mathbf e_H\wedge\mathbf e_J$.
The induced operator is therefore $D_B$.

Exterior multiplication by $\sum_{i\in T}X_i^{p-1}B_i\ket i$
also preserves the filtration. A subset containing the inserted
label satisfies the ideal condition by the new factor $B_i$.
Insertion in $J$ vanishes on restriction, and otherwise the new
$B_i$ is divided out, leaving $\alpha$ on each value.
If $B'_i$ replaces $B_i$, the level increases by at most one,
since deleting the inserted label from an $(l+2)$-set leaves at
least $l+1$ old labels.

\begin{proof}[Proof of Lemma~\ref{lem:transfer}]
We use the filtration twice, with $B=V$ to solve a sequence
of equations and with $B=L$ to decompose its last term after
coefficient extraction. The supports that require lifting have
size at most $2h+1\le s+1$, so both families are independent
on each support.

Starting with $F_1=F$, we construct
\begin{equation}\label{eq:tower}
 \Delta F_j=A F_{j-1},\qquad
 F_j\in\mathcal F_j(V),\qquad
 \deg F_j=(2j,(p-2)j,j,D),\qquad 2\le j\le h .
\end{equation}
The right side is $\Delta$-closed by hypothesis for $j=2$, and
by anticommutation and $A^2=0$ thereafter.
It belongs to $\mathcal F_j(V)$ by its $y$-degree.
Descend the levels $l=j,\ldots,0$. For each $l$-set $J$ a value
of the right side has exterior, $x$ and $v$ degrees
\[
            t=2j-1-l,\qquad x'=(p-2)j+1,\qquad v'=D-2j+1+l .
\]
Here $t\ge1$. The active dimensions are $\ell,s+2-l$ and the number
of labels is their sum minus one. We have
$v'\ge m-2h\ge1$, so Lemma~\ref{lem:positive} gives a
$D_V$-primitive for each value. Lift the primitives and subtract their $\Delta$-images
from the right side. The remainder is still closed and has smaller
level. This proves \eqref{eq:tower}.

Put $P_j=\mathcal T F_j$ for $1\le j\le h$ and apply
$\mathcal T$ to~\eqref{eq:tower}. Then
\[
       \Delta P_j=A P_{j-1}\quad(2\le j\le h),\qquad
       \deg P_j=(2j,(p-2)j,D-u+j,u).
\]
In particular $\Delta(AP_h)=0$, by $A^2=0$ for $h\ge2$ and
by the hypothesis on $F$ for $h=1$, when no lifting was needed.
We show in the other filtration
that
\begin{equation}\label{eq:top}
                     P_h=\Delta Q_h+A K_h
                     \qquad\text{in }\mathcal M .
\end{equation}
Start at level $u$ for $B=L$, using the $v$-degree. At any
level $l\le u$ a value $f$ of the current remainder has exterior,
$x$ and $y$ degrees
\[
                  t=2h-l,\qquad x'=(p-2)h,\qquad y'=D-u-h+l .
\]
If $y'<0$ the value is zero. Otherwise $t\ge 2h-u\ge1$ and
$D_L\alpha f=0$. The dimensions are $\ell,s+1-l$, with precisely
their sum in labels. Identity~\eqref{eq:cubic} survives restriction to $L_i=0$
for $i\in J$. By~\eqref{eq:window}, $\delta=u-u_0$ is either
zero or one. Substituting
$u=2m-1-\ell+\delta$, $D=m-1$ and $s=pm-\ell$ gives
\begin{equation}\label{eq:balance}
 \begin{aligned}
 t+2y'+1&=2D-2u+l+1=\ell-\delta-(u-l),\\
 x'+(p-2)y'+p-1-(s+1-l)&=\delta-1-(p-1)(u-l).
 \end{aligned}
\end{equation}
The first case of Lemma~\ref{lem:ordinary} applies unless
$\delta=1$ and $l=u$. In this exceptional case $p=3$ because for $p=2$ the
chosen $u$ equals $u_0$. Thus $t+2y'+1=\ell-1$ and
\[
        x'+(p-2)y'+p-1=s+1-l=m+1\le\ell-1 ,
\]
where $\ell\ge(3m+2)/2$. This is the second case
of Lemma~\ref{lem:ordinary}.
Thus in either case
$f=D_L Q'+\alpha K'$. Lifting both terms and subtracting their
$\Delta$- and $A$-images leaves a form still killed by $\Delta A$
at a lower level. This proves \eqref{eq:top}.

To descend from $P_h$ to $P_1$, consider an $A$-closed
form in $\mathcal M_t$ with $1\le t\le 2h-2$.
By~\eqref{eq:window} and~\eqref{eq:size}, $2h-2\le u<\ell$.
At level $l$ of the $L$-filtration its values are $\alpha$-closed
in exterior degree $t-l<\ell$. At $l=t$ they vanish by
Lemma~\ref{lem:pure}(1) in degree zero. At each lower level,
lift the $\alpha$-primitives given by the same lemma and subtract
their $A$-images. Since $A^2=0$, the remainder is still closed.
Thus the original form belongs to $A\mathcal M_{t-1}$.

If $P_j=\Delta Q_j+A K_j$ for $j\ge2$, then
$A(P_{j-1}+\Delta K_j)=0$. Applying the preceding observation
at $t=2j-2$ gives the same decomposition at $j-1$.
At $j=1$, the $x$-degree is $p-2$, whereas $A$ raises it by
$p-1$. Taking homogeneous components gives
$\mathcal T F=P_1=\Delta Q_1$. For $p=2$ this means
$\mathcal T F=0$, since $\Delta$ raises the $x$-degree by one.
\end{proof}

\section{Restriction to a plane}\label{sec:plane}

Proposition~\ref{prop:last} leaves only odd $k$ in
characteristic two. In fact, the following argument uses
Proposition~\ref{prop:common} directly and works for either
parity of $k$. Let $p=2$, so $q=2m$, and put $Z_i=v_i^{[m]}$.
The entries of $Z_i$ are the square roots of those of $v_i$.
Comparing coefficients of the coordinates of $v$ in the first
identity of~\eqref{eq:orth} and taking square roots in $K[x]$
gives
\begin{equation}\label{eq:root}
                         \sum_{i\in\Omega} X_i Z_i=0 .
\end{equation}
Since $p-2=0$, all entries of the two-forms $H_a$ are independent
of $x$. This allows us to read a contraction identity as a
separate identity for every row of the matrix of the $X_i$.

Fix $k-2$ labels $J$ and put $O=\Omega\setminus J$.
The space $U=\bigcap_{a\in J}\ker V_a$ has dimension two.
Choose coordinates on $U$. Here $L_i$ denotes the restriction to
$U$, with coefficient column $b_i=(b_{i1},b_{i2})^{\mathsf T}$.
Put
\[
 L_i(y)=(V_i|_U)(y)=b_i^{\mathsf T}y,\qquad
 \xi_i=(b_{i2},b_{i1})^{\mathsf T}\qquad (i\in O).
\]
The forms $L_i$ are pairwise independent, since adjoining the
$k-2$ forms indexed by $J$ gives a basis. The nodes $\xi_i$
are specific representatives of their projective zeros.

\begin{lemma}\label{lem:pencil}
There is a vector $P(y)$ of $k$ homogeneous binary forms of
degree $m$ on $U$ such that
\[
                         P(\xi_i)=Z_i\qquad(i\in O).
\]
\end{lemma}

\begin{proof}
Write $\Delta_O=\sum_{i\in O}X_i\partial_i$ and put
$B=\sum_{i\in O}L_i(y)^m\ket i$.
For each $a\in J$ restrict $v$ in~\eqref{eq:common} to
$y\in U$ and retain the entries on $O$. Denote the resulting
two-form by $R_a$. The discarded entries are zero by
\eqref{eq:div}, so
\[
                  \Delta_O R_a=X_a B,\qquad \Delta_O B=0 .
\]
The second equality follows from~\eqref{eq:orth}.
To cancel $X_a B$ for all $a\in J$ at once, use the vector-valued
one-form $C=\sum_{i\in O} Z_i\ket i$. By~\eqref{eq:root} we have
$\Delta_O C=\sum_{a\in J} X_a Z_a$ in characteristic two. Hence
\[
             Q=C\wedge B+\sum_{a\in J} Z_a R_a,\qquad
             \Delta_O Q=0 .
\]

Let $r_i=b_i^{[m]}$. The two rows of the matrix with columns
$r_i$ span the kernel of the coefficient matrix of the $X_i$
on $O$. Indeed they are relations by~\eqref{eq:orth} restricted
to $U$, they are independent, and $|O|=\ell+2$. Since $Q$ is
independent of $x$, contraction by each row of the coefficient
matrix kills it. Its exterior part therefore lies in the exterior
square of this two-dimensional kernel, as is seen by choosing
a basis adapted to the kernel. Thus for a vector $P$ of forms
of degree $m$,
\[
                       Q_{ij}=\det(r_i,r_j)P(y).
\]
At $\xi_i$ the entries $(R_a)_{ij}$ vanish by~\eqref{eq:div}.
For $j\ne i$ we find
\[
          \det(r_i,r_j)P(\xi_i)=Z_i L_j(\xi_i)^m
                               =Z_i\det(r_i,r_j).
\]
The determinant is nonzero, proving the lemma.
\end{proof}

Equivalently we may use nodes $\xi_i=J_0(L_i)$ for any
isomorphism $J_0:U^*\to U$ satisfying $\lambda(J_0\lambda)=0$
for all $\lambda\in U^*$. In a basis such an isomorphism is
a nonzero scalar multiple of the coordinate interchange above.
Homogeneity absorbs the common scalar in $P$.

We compare the interpolants on the lines of a projective plane.
Fix $k-3$ labels $D_0$ and choose coordinates on the three-space
$\bigcap_{a\in D_0}\ker V_a$. Write the remaining restrictions
as $\ell_i(y)=a_i^{\mathsf T}y$. There are
\[
                     N=q+5-k=2m+5-k
\]
of them, and any three are independent. Thus the projective lines
$\ell_i=0$ have no triple intersection. Set $y_{ij}=a_i\times a_j$.
There is a linear projection $\pi:K^k\to K^3$ such that
$\pi Z_i=a_i^{[m]}$, obtained by raising the entries of the
restriction matrix to the $m$th power.

On the line $\ell_i=0$ apply Lemma~\ref{lem:pencil} with
$J=D_0\cup\{i\}$. The map $w\bmod Ka_i\mapsto a_i\times w$
identifies the dual of $\ker\ell_i$ with $\ker\ell_i$ and
satisfies $w^{\mathsf T}(a_i\times w)=0$. Thus the lemma gives
a vector $P_i$ with $P_i(y_{ij})=Z_j$ for $j\ne i$.
Since $y_{ij}=y_{ji}$ in characteristic two, the two
prescriptions agree at the same vector, giving
\[
 Z_i\wedge P_i(y_{ij})=Z_i\wedge Z_j
     =Z_j\wedge Z_i=Z_j\wedge P_j(y_{ji}).
\]

The prescriptions $Z_i\wedge P_i$ extend to a homogeneous
polynomial $M(y)$ of degree $m$ with values in $\bigwedge^2 K^k$.
Indeed, add the lines one at a time. On the next line the
discrepancy vanishes at its distinct intersections with all
earlier lines. It is divisible by the product of their restricted
equations. Lift the quotient and multiply by the original product
to make a correction. When the product has degree above $m$ the
discrepancy is already zero. We have obtained
\begin{equation}\label{eq:plane}
       M|_{\ker\ell_i}=Z_i\wedge P_i,\qquad
       M(y_{ij})=Z_i\wedge Z_j,\qquad
       (\textstyle\bigwedge^2\pi)M(y)=y^{[m]},
\end{equation}
where the last identity uses the cross product to identify
$\bigwedge^2 K^3$ with $K^3$. Indeed, the two sides agree at
every $y_{ij}$ by Frobenius. A form of degree $m$ vanishing
at these nodes restricts to a binary form with $N-1$ distinct
projective zeros on each line. Since $k\le m+1$ we have
$N-1\ge m+3$, so all these restrictions vanish identically.
Hence the product of all $N$ line equations divides it, which proves
the identity.

We count the linear factors of the Pfaffians of order four of $M$.
The remaining $Z_i$ span $K^k$, since $N\ge k$ by
\eqref{eq:params}. Choose $k$ of them as a basis. For any
four coordinates, denoted for simplicity by $1,2,3,4$, the
Pfaffian
\[
                    M_{12}M_{34}-M_{13}M_{24}+M_{14}M_{23}
\]
vanishes on each line $\ell_i=0$, since every decomposable
bivector as in~\eqref{eq:plane} satisfies this quadratic relation. On each of the $k-4$ lines corresponding
to the other basis vectors, all six entries in the expression
vanish. The corresponding line equations divide the Pfaffian
twice. The total degree of the required factors is therefore
\[
                         N+k-4=q+1>2m .
\]
All four-row Pfaffians vanish identically. This remains true
in every basis, since evaluating this expression on four
covectors gives an alternating multilinear form in them.

Now choose coordinates in which $\pi$ selects the first three
entries. For every $j>3$ the Pfaffian on $1,2,3,j$ and the
projection in~\eqref{eq:plane} give
\[
                y_1^m M_{1j}+y_2^m M_{2j}+y_3^m M_{3j}=0 .
\]
A monomial of degree $2m$ divisible by two distinct $y_i^m$
must be their product. Hence in $(M_{1j},M_{2j},M_{3j})^{\mathsf T}$ only the pure
powers $y_1^m,y_2^m,y_3^m$ can occur. Comparison of the
coefficients of $y_i^{2m}$ and $y_i^m y_h^m$ for $i\ne h$
shows that the $3\times3$ matrix multiplying $y^{[m]}$ is
alternating.
Such a matrix acts by taking the cross product with
a constant vector $c$. Writing $B=(M_{ih})_{1\le i,h\le3}$,
we therefore have
\[
 (M_{1j},M_{2j},M_{3j})^{\mathsf T}
   =c\times y^{[m]}=y^{[m]}\times c=Bc
\]
in characteristic two.

Fix one $j>3$ and let $\lambda_h$ denote the coordinate
functionals in this basis. The covector
$\lambda=\lambda_j-\sum_{h=1}^3 c_h\lambda_h$ is nonzero.
Evaluating the three identities at $y_{ab}$ gives
\[
             \lambda(Z_b)\pi Z_a-\lambda(Z_a)\pi Z_b=0 .
\]
The two projected columns are independent for every distinct
pair $a,b$ outside $D_0$. Hence $\lambda$ vanishes on all
the remaining $Z_a$, contrary to the fact that they span $K^k$. This excludes the last case of~\eqref{eq:params}.

We return to the notation of Section~\ref{sec:start}.

\begin{proof}[Proof of Theorem~\ref{thm:main}]
Dimension requires $n\ge k$. The extended Reed--Solomon construction
in Section~\ref{sec:start} gives all lengths from $k$ to $q+1$.
For even $q$ and $k=3$, adjoin the column $(0,1,0)^{\mathsf T}$
to that construction. Its determinant with the columns at distinct
$t,u\in\F_q$ is $(t-u)^2\ne0$, and its determinant with a finite
column and the last coordinate vector is a unit. This gives
length $q+2$ in rank three and, by duality, in rank $q-1$.

Suppose an arc has at least $q+2$ columns. Retain $q+2$ columns
and take the smaller rank by Gale duality. Rank two is impossible
since the projective line has only $q+1$ points.
Sections~\ref{sec:fibres}--\ref{sec:plane} exclude every rank from
four to $(q+2)/2$.

In rank three, each of the $q+1$ lines through an arc point
contains at most one other arc point. Hence the length is at
most $q+2$. At equality every line meeting the arc meets it
in two points. The lines through any point outside the arc
therefore partition the arc into pairs, forcing $q$ to be even.

Thus length $q+2$ is possible only for even $q$ in ranks
$3$ and $q-1$. Neither exceptional rank is in the stated range
when $q=2$, and the two coincide when $q=4$.
For even $q\ge8$, suppose a rank-$(q-1)$ arc has at least
$q+3$ columns. Keep $q+3$ columns and take a Gale dual,
of rank $(q+3)-(q-1)=4$. Retaining $q+2$ columns of this dual
contradicts the exclusion of rank four above.
\end{proof}


\begin{thebibliography}{99}
\hypersetup{urlcolor=black}
\setlength{\rightskip}{0pt plus 0.4em}

\bibitem{Ball}
S.~Ball, \href{https://doi.org/10.4171/JEMS/316}{On sets of vectors of a
finite vector space in which every subset of basis size is a basis},
\emph{J. Eur. Math. Soc.} \textbf{14} (2012), no.~3, 733--748.

\bibitem{BallExt}
S.~Ball, \href{https://doi.org/10.1007/s40879-017-0193-x}{Extending
small arcs to large arcs}, \emph{Eur. J. Math.} \textbf{4} (2018),
no.~1, 8--25.

\bibitem{BDB}
S.~Ball and J.~De Beule, \href{https://doi.org/10.1007/s10623-012-9658-6}{On
sets of vectors of a finite vector space in which every subset of basis
size is a basis II}, \emph{Des. Codes Cryptogr.} \textbf{65} (2012),
no.~1--2, 5--14.

\bibitem{BLsurvey}
S.~Ball and M.~Lavrauw, \href{https://doi.org/10.4171/EMSS/33}{Arcs in
finite projective spaces}, \emph{EMS Surv. Math. Sci.} \textbf{6} (2019),
no.~1--2, 133--172.

\bibitem{Bose}
R.~C.~Bose, Mathematical theory of the symmetrical factorial design,
\emph{Sankhy\=a} \textbf{8} (1947), 107--166.

\bibitem{EvenFirst}
B.~Chen and J.~Huang, \emph{On the MDS conjecture in even characteristic},
\href{https://arxiv.org/abs/2610.28208v1}{\mbox{arXiv:2610.28208v1}},
 2026.  

\bibitem{CHZ}
B.~Chen, J.~Huang, and G.~Zhang, \emph{MDS conjecture in characteristic at least five},
\href{https://arxiv.org/abs/2612.20692v1}{\mbox{arXiv:2612.20692v1}},~2026.

\bibitem{Chowdhury}
A.~Chowdhury, \href{https://doi.org/10.37236/5713}{Inclusion matrices
and the MDS conjecture}, \emph{Electron. J. Combin.} \textbf{23} (2016),
no.~4, Paper P4.29, 25~pp.

\bibitem{Fan}
X.~Fan, \emph{A linear-in-$q$ range of dimensions for the MDS conjecture
over $\mathbb F_q$ in odd characteristic},
\href{https://arxiv.org/abs/2610.03740v2}{\mbox{arXiv:2610.03740v2}},~2026.

\bibitem{Glynn}
D.~G.~Glynn, \href{https://doi.org/10.1016/0012-365X(86)90067-1}{The
non-classical $10$-arc of $\mathrm{PG}(4,9)$}, \emph{Discrete Math.}
\textbf{59} (1986), 43--51.

\bibitem{Kumar}
P.~Kumar, \emph{Resolution of the Linear MDS Conjecture
over Finite Fields of Even Order},
\href{https://github.com/PranavaKCode/EvenOrderMDS/blob/main/docs/report.pdf}{report}
and \href{https://github.com/PranavaKCode/EvenOrderMDS}{Lean formalization},
Palomar record PALOMAR-2026-10-15-000014, version~1, 2026.

\bibitem{RS}
I.~S.~Reed and G.~Solomon, \href{https://doi.org/10.1137/0108018}{Polynomial
codes over certain finite fields}, \emph{J. Soc. Indust. Appl. Math.}
\textbf{8} (1960), no.~2, 300--304.

\bibitem{Segre}
B.~Segre, \href{https://doi.org/10.1007/BF02410779}{Curve razionali
normali e $k$-archi negli spazi finiti},
\emph{Ann. Mat. Pura Appl.} (4) \textbf{39} (1955), 357--379.

\bibitem{SegreOvals}
B.~Segre, \href{https://doi.org/10.4153/CJM-1955-045-x}{Ovals in a
finite projective plane}, \emph{Canad. J. Math.} \textbf{7} (1955),
414--416.

\bibitem{Singleton}
R.~C.~Singleton, \href{https://doi.org/10.1109/TIT.1964.1053661}{Maximum
distance $q$-nary codes}, \emph{IEEE Trans. Inform. Theory} \textbf{10}
(1964), no.~2, 116--118.

\end{thebibliography}
\end{document}